\documentclass[12pt,a4paper]{article}
\usepackage[a4paper,margin=15mm]{geometry}
\usepackage[T1]{fontenc}
\usepackage{lmodern}
\usepackage{amsmath,amssymb,amsthm}
\usepackage{needspace}
\usepackage{tikz}
\usepackage[hidelinks]{hyperref}
\newtheorem{theorem}{Theorem}[section]
\newtheorem{corollary}[theorem]{Corollary}
\newtheorem{lemma}[theorem]{Lemma}
\newtheorem{proposition}[theorem]{Proposition}
\begin{document}
\title{Cooperative colorings of outerplanar graphs\thanks{Supported by the National Natural Science Foundation of China (No. 12501495) and Shaanxi Fundamental Science Research Project for Mathematics and Physics (Grant No.\,25JSQ050).}}
\author{Xuqing Bai\and Bi Li \and Xin Zhang}
\date{}
\maketitle
\begin{center}
School of Mathematics and Statistics, Xidian University, Xi'an 710071, China\\[2pt]
\small\texttt{baixuqing@xidian.edu.cn}, \texttt{libi@xidian.edu.cn}, \texttt{xzhang@xidian.edu.cn}
\end{center}
\makeatother
\newcommand{\coop}{\chi_{\mathrm{cp}}}

\definecolor{one}{RGB}{192,49,48}
\definecolor{two}{RGB}{34,91,171}
\definecolor{three}{RGB}{25,125,83}
\definecolor{four}{RGB}{170,125,0}
\tikzset{vertex/.style={circle,draw,fill=white,inner sep=0pt,minimum size=17pt,font=\small},markedvertex/.style={vertex,fill=gray!22}, edge/.style={line width=0.95pt}}
\newcommand{\forestpanel}[3]{%
\begin{scope}[shift={(#1)}]
\node[font=\bfseries\small] at (1.8,2.85) {#2};
\foreach \n/\x/\y in {0/0/2,1/1.8/2,2/3.6/2,3/0/1,4/1.8/1,5/3.6/1,6/0/0,7/1.8/0,8/3.6/0}{\coordinate (p\n) at (\x,\y);}
#3
\foreach \n in {0,1,2}{\node[markedvertex] at (p\n) {\n};}
\foreach \n in {3,4,5,6,7,8}{\node[vertex] at (p\n) {\n};}
\end{scope}}

\begin{abstract}
A cooperative coloring of graphs on a common vertex set is a choice of one independent set in each graph such that their union covers the vertex set.
The cooperative chromatic number of a graph class is the
least positive integer $m$ such that any $m$ graphs from
the class on a common vertex set admit a cooperative coloring.
We prove that, for every integer $\Delta\geq3$, this number is at most $\Delta+1$ for outerplanar graphs of maximum degree at most $\Delta$.
Together with a known lower bound for subcubic trees, this gives the exact value four for subcubic outerplanar graphs.
We also construct four trees of maximum degree four on a common vertex set with no cooperative coloring.
It follows that, under the maximum degree bound of four,
the cooperative chromatic number is five for both trees
and outerplanar graphs.
The result for trees answers a question of Bai, Li, Xu, and Zhang.
\end{abstract}



\fontsize{11.5pt}{13.8pt}\selectfont
\section{Introduction}
All graphs are finite and simple except for the auxiliary multigraphs in Section~\ref{sec:trees}. A graph is \emph{subcubic} if its maximum degree is at most three.
A \emph{cooperative coloring} of graphs $G_1,\ldots,G_m$ on a common vertex set $V$ is a choice of independent sets $I_i$ in $G_i$ such that $I_1\cup\cdots\cup I_m=V$.
The graphs need not be distinct. For a graph class $\mathcal C$, the \emph{cooperative chromatic
number} $\coop(\mathcal C)$ is the least positive integer $m$
such that any $m$ graphs in $\mathcal C$ on a common vertex
set admit a cooperative coloring.
If no such integer exists, we set $\coop(\mathcal C)=\infty$.

Aharoni, Holzman, Howard, and Spr\"ussel~\cite{AHHS}
formulated cooperative coloring as an independent transversal problem.
Under this formulation, Haxell's theorem~\cite{Haxell} implies that,
for every $\Delta\ge1$, any $2\Delta$ graphs of maximum degree at
most $\Delta$ on a common vertex set admit a cooperative coloring.
On the other hand, it was shown in~\cite{AHHS} that for every
$\Delta\ge2$, there exist $\Delta+1$ such graphs with no cooperative
coloring.
A result of Loh and Sudakov~\cite{LS} implies that
$\Delta+o(\Delta)$ graphs suffice as $\Delta\to\infty$.

Cooperative colorings have also been studied for several classes of graphs.
For chordal graphs, a result of Aharoni, Berger, and Ziv~\cite{ABZ} implies that $\Delta+1$ graphs suffice.
Aharoni, Berger, Chudnovsky, Havet, and Jiang~\cite{ABCHJ} obtained bounds for trees and bipartite graphs and observed that trees and forests of maximum degree at most $\Delta$ have the same cooperative chromatic number for $\Delta\ge2$.
Bradshaw~\cite{Bradshaw} improved the lower bound for forests and determined the asymptotic behavior of the cooperative chromatic number of star forests.
Bai, Li, Xu, and Zhang~\cite{BLXZ} constructed three subcubic trees on a common vertex set with no cooperative coloring.
Together with the bound for chordal graphs, this shows that the cooperative chromatic number of subcubic trees is four.
In the same paper, the authors studied wheels and graphs whose components are balanced complete bipartite graphs or generalized theta graphs.
For each fixed $k\ge1$, Bradshaw and Masa\v{r}\'ik~\cite{BM} obtained an $O(\log\Delta)$ upper bound for the cooperative chromatic number of $k$-degenerate graphs of maximum degree at most $\Delta$.
The notion of cooperative coloring has also been extended to hypergraphs~\cite{BLLZ} and matroids~\cite{BCGM}.

A graph is \emph{outerplanar} if it has a plane embedding in which every vertex lies on the boundary of the unbounded face.
Write $\mathcal O_\Delta$ and $\mathcal T_\Delta$ for the classes of outerplanar graphs and trees, respectively, of maximum degree at most $\Delta$.
Since every outerplanar graph is $2$-degenerate, the result of Bradshaw and Masa\v{r}\'ik~\cite{BM} gives $\coop(\mathcal O_\Delta)=O(\log\Delta)$ as $\Delta\to\infty$.
We prove that $\coop(\mathcal O_\Delta)\leq \Delta+1$ for every $\Delta\geq3$ and show that this bound is sharp for $\Delta\in\{3,4\}$.

\begin{theorem}\label{thm:outermain}
For every integer $\Delta\ge3$, we have $\coop(\mathcal O_\Delta)\le\Delta+1$. Moreover,
\[
\coop(\mathcal O_3)=4\qquad\text{and}\qquad\coop(\mathcal O_4)=5.
\]
\end{theorem}

The upper bound $\coop(\mathcal O_\Delta)\leq\Delta+1$ follows
from the closed-neighborhood criterion in Theorem~\ref{thm:main}
and a well-known structural lemma for outerplanar graphs.
Since every tree is outerplanar, the three subcubic trees
with no cooperative coloring constructed by Bai, Li, Xu,
and Zhang~\cite{BLXZ} give the lower bound
$\coop(\mathcal O_3)\geq4$.
To establish the lower bound $\coop(\mathcal O_4)\geq5$,
we prove the following.

\begin{proposition}\label{prop:trees}
There exist four trees of maximum degree four on a common vertex set with no cooperative coloring.
\end{proposition}

Proposition~\ref{prop:trees} and Theorem~\ref{thm:outermain}
yield the following corollary, which answers the second part of
Problem~4.2 posed by Bai, Li, Xu, and Zhang~\cite{BLXZ}.

\begin{corollary}\label{cor:trees}
$\coop(\mathcal T_4)=5$.
\end{corollary}

We use two equivalent formulations of cooperative coloring.
In Section~\ref{sec:criterion}, we prove the upper bound in
Theorem~\ref{thm:outermain} via independent transversals.
In Section~\ref{sec:trees}, we prove Proposition~\ref{prop:trees}
via adapted colorings of edge-colored multigraphs.

\section{An upper bound for outerplanar graphs}\label{sec:criterion}
\setlength{\abovedisplayskip}{4pt plus 2pt minus 1pt}
\setlength{\belowdisplayskip}{4pt plus 2pt minus 1pt}
\setlength{\belowdisplayshortskip}{4pt plus 2pt minus 2pt}
For $v\in V(H)$, let $N_H(v)$ be its neighborhood and let $N_H[v]=N_H(v)\cup\{v\}$. For an edge $uv$, put $N_H[u,v]=N_H[u]\cup N_H[v]$. Subgraphs may be obtained by deleting vertices and edges.

\begin{theorem}\label{thm:main}
Let $k$ be a positive integer and let $\mathcal C$ be a graph class. Suppose that every nonempty subgraph $H$ without isolated vertices of every graph in $\mathcal C$ has an edge $uv$ satisfying
\[
|N_H[u,v]|\le k.
\]
Then $\coop(\mathcal C)\le k$.
\end{theorem}

Theorem~\ref{thm:main} can also be deduced from
Corollary~3.6 and Theorem~3.7 of Aharoni, Holzman, Howard,
and Spr\"ussel~\cite{AHHS} using topological methods.
Here we give a self-contained, purely combinatorial proof
based on parity arguments.

\subsection{A parity lemma for independent sets}\label{sec:counts}
Throughout this section, families of sets may be empty and have no repeated members.
For a family $\mathcal A$ and a set $S$, let $d_{\mathcal A}(S)=|\{A\in\mathcal A:S\subseteq A\}|$ be the number of members of $\mathcal A$ containing $S$.
If every member of $\mathcal A$ has size $|S|$, then $d_{\mathcal A}(S)=1$ if $S\in\mathcal A$ and $d_{\mathcal A}(S)=0$ otherwise.

\begin{lemma}\label{lem:fill}
Let $k\ge1$ and $r\ge0$ be integers, and let $F$ be a graph with $|V(F)|>kr$.
Suppose that every nonempty subgraph $H$ of $F$ without isolated vertices has an edge $uv$
with $|N_H[u,v]|\le k$.
Let $\mathcal Z$ be a family of independent $r$-sets in $F$.
If $r\ge1$, suppose that every $(r-1)$-set in $V(F)$ is contained in an even number of members of $\mathcal Z$.
Then there is a family $\mathcal B$ of independent $(r+1)$-sets in $F$ such that, for every $r$-set $S\subseteq V(F)$,
\[
d_{\mathcal B}(S)\text{ is odd}\quad\Longleftrightarrow\quad S\in\mathcal Z.
\]
\end{lemma}

\begin{proof}
We prove the lemma for all $r\ge0$ simultaneously by induction on $|E(F)|$.
If $\mathcal Z=\varnothing$, take $\mathcal B=\varnothing$.
If $r=0$ and $\mathcal Z=\{\varnothing\}$, take $\mathcal B=\{\{w\}\}$ for any $w\in V(F)$.
Such a vertex exists since $|V(F)|>0$. Henceforth assume $r\ge1$.

\medskip\noindent\textbf{Case 1.} \emph{$F$ has an isolated vertex $w$.}\par\nobreak
\noindent Let $\mathcal B=\{Z\cup\{w\}:Z\in\mathcal Z,\ w\notin Z\}$. Every member of $\mathcal B$ is independent.
For an $r$-set $S$ avoiding $w$, the only possible member of $\mathcal B$ containing $S$ is
$S\cup\{w\}$, which belongs to $\mathcal B$ exactly when $S\in\mathcal Z$.

Now suppose that $w\in S$ and put $Q=S\setminus\{w\}$.
By construction, $d_{\mathcal B}(S)$ counts the members of $\mathcal Z$ that contain $Q$ and avoid $w$.
Since $|Q|=r-1$, the only $r$-set containing both $Q$ and $w$ is $Q\cup\{w\}=S$. Hence
\[
d_{\mathcal B}(S)=
\begin{cases}
d_{\mathcal Z}(Q)-1, & \text{if } S\in\mathcal Z,\\
d_{\mathcal Z}(Q),   & \text{if } S\notin\mathcal Z.
\end{cases}
\]
Since $d_{\mathcal Z}(Q)$ is even, $d_{\mathcal B}(S)$ is odd exactly when $S\in\mathcal Z$.

\medskip\noindent\textbf{Case 2.} \emph{$F$ has no isolated vertices.}\par\nobreak
\noindent Choose $uv\in E(F)$ with $|N_F[u,v]|\le k$.
Both $F-uv$ and $R=F-N_F[u,v]$ inherit the subgraph condition and have fewer edges than $F$.
By induction applied to $F-uv$ and $\mathcal Z$, we obtain a family $\mathcal B$ of independent
$(r+1)$-sets in $F-uv$ satisfying the required parity condition.
The members of $\mathcal B$ that fail to be independent in $F$ are precisely those containing
both $u$ and $v$.

Simply deleting these members may change the parity of $d_{\mathcal B}(S)$.
We shall construct a family $\mathcal B'$ of independent $(r+1)$-sets in $F$ such that
$d_{\mathcal B'}(S)\equiv d_{\mathcal B}(S)\pmod 2$ for every $r$-set $S$.

To record the members of $\mathcal B$ containing both $u$ and $v$, let
\[
\mathcal D=\{B\setminus\{u,v\}:B\in\mathcal B,\ \{u,v\}\subseteq B\}.
\]
Each member of $\mathcal D$ is an independent $(r-1)$-set in $R$, since no other vertex of
such a $B$ is adjacent to $u$ or $v$. We apply the induction hypothesis to $R$ and
$\mathcal D$ with $r-1$ in place of $r$. If $r=1$, the new parameter is $0$, so the
lemma imposes no evenness condition on $\mathcal D$. If $r\ge2$, then for every
$(r-2)$-set $Q\subseteq V(R)$,
\[
d_{\mathcal D}(Q)=d_{\mathcal B}(Q\cup\{u,v\}).
\]
This number is even by the choice of $\mathcal B$, since $Q\cup\{u,v\}$ contains the edge
$uv$ of $F$ and hence does not belong to $\mathcal Z$.
Since $|V(R)|\ge |V(F)|-k>k(r-1)$, induction gives a family
$\mathcal A$ of independent $r$-sets in $R$ such that, for every $(r-1)$-set $D\subseteq V(R)$,
\[
d_{\mathcal A}(D)\text{ is odd}\quad\Longleftrightarrow\quad D\in\mathcal D.
\]

Start with $\mathcal B$ and consider the members of $\mathcal A$ one at a time.
For each $A\in\mathcal A$, put $X=A\cup\{u,v\}$. The $(r+1)$-subsets of $X$ are
\[
A\cup\{u\},\qquad A\cup\{v\},\qquad
(A\setminus\{a\})\cup\{u,v\}\quad(a\in A).
\]
For each of these sets $T$, remove $T$ if it belongs to the current family and add it
otherwise. The same set may be added and removed several times. Let $\mathcal B'$ be the
family obtained after all members of $\mathcal A$ have been considered.

Fix an $r$-set $S$ and consider the step corresponding to $A$.
If $S\nsubseteq X$, none of the sets added or removed contains $S$.
If $S\subseteq X$, then $|X|=r+2$ and $|S|=r$, so we may write
$X\setminus S=\{x,y\}$. The only $(r+1)$-subsets of $X$ containing $S$ are
$S\cup\{x\}$ and $S\cup\{y\}$. We add both, remove both, or add one and remove the other.
Thus the number of members containing $S$ changes by $2$, $-2$, or $0$.
It follows that $d_{\mathcal B'}(S)\equiv d_{\mathcal B}(S)\pmod 2$.

It remains to show that no member of $\mathcal B'$ contains both $u$ and $v$.
Any such set in the original family or in the construction has the form
$T=D\cup\{u,v\}$ for some $(r-1)$-set $D\subseteq V(R)$.
For a fixed $A\in\mathcal A$, we add or remove $T$ exactly once if $D\subseteq A$
and leave it unchanged otherwise, since
\[
T\subseteq A\cup\{u,v\}\quad\Longleftrightarrow\quad D\subseteq A.
\]
Thus the total number of times we add or remove $T$ is
$|\{A\in\mathcal A:D\subseteq A\}|=d_{\mathcal A}(D)$.
If $T\in\mathcal B$, then $D\in\mathcal D$, so this number is odd and $T$ is absent at the end.
If $T\notin\mathcal B$, then $D\notin\mathcal D$, so this number is even and $T$ is again absent.

Every member of $\mathcal B'$ retained from $\mathcal B$ is therefore independent in $F$.
Every new member is of the form $A\cup\{u\}$ or $A\cup\{v\}$ and is independent in $F$
because $A$ is independent in $R=F-N_F[u,v]$. Hence $\mathcal B'$ has the required properties.
\end{proof}

\subsection{Proof of Theorem~\ref{thm:main}}\label{sec:mainproof}

A \emph{transversal} of a partition of the vertex set of a graph is a set consisting of exactly one vertex from each part.
If this set is independent in the graph, it is called an \emph{independent transversal}.
We recall the correspondence of Aharoni, Holzman, Howard, and Spr\"ussel~\cite[Section~2]{AHHS}.
Given graphs $G_1,\ldots,G_k$ on a common vertex set $V$, let $F$ be the disjoint union of copies of these graphs.
Denote the copy of $v$ in the $i$th graph by $(v,i)$, and put
\[
P_v=\{(v,1),\ldots,(v,k)\}\qquad(v\in V).
\]
The graphs $G_1,\ldots,G_k$ admit a cooperative coloring if and only if the partition $(P_v)_{v\in V}$ of $V(F)$ admits an independent transversal.
Indeed, given a cooperative coloring $(I_1,\ldots,I_k)$, choose for each $v\in V$ one index $i$ with $v\in I_i$ and select $(v,i)$.
The selected vertices form an independent transversal, since the vertices selected in the $i$th copy correspond to a subset of $I_i$.
Conversely, an independent transversal $T$ gives a cooperative coloring by taking
\[
I_i=\{v\in V:(v,i)\in T\}\qquad(1\le i\le k).
\]

\begin{proof}
Let $G_1,\ldots,G_k\in\mathcal C$ have common vertex set $V$.
With $F$ and $P_v$ as above, it suffices to find an independent transversal of $(P_v)_{v\in V}$.
For $J\subseteq V$, let
\[
F_J=F\Bigl[\bigcup_{v\in J}P_v\Bigr].
\]
We have $|V(F_J)|=k|J|$. To verify the graph hypothesis of Lemma~\ref{lem:fill},
let $H$ be a nonempty subgraph of $F_J$ without isolated vertices, and let $C$ be a component of $H$.
Then $C$ has no isolated vertices and is a subgraph of a copy of some $G_i$.
By hypothesis, $C$ has an edge $xy$ with $|N_C[x,y]|\le k$.
Since $C$ is a component of $H$, we have $N_H[x,y]=N_C[x,y]$.

For each $J\subseteq V$, we construct by induction on $|J|$ a family $\mathcal L_J$
of independent $|J|$-sets in $F_J$ with two properties. First, an odd number of
members of $\mathcal L_J$ are transversals of $(P_w)_{w\in J}$. Second, if
$J\ne\varnothing$, then for every $(|J|-1)$-set $S\subseteq V(F)$,
\begin{equation*}\tag{P}\label{eq:family-parity}
d_{\mathcal L_J}(S)\equiv
\sum_{v\in J}d_{\mathcal L_{J\setminus\{v\}}}(S)\pmod 2.
\end{equation*}
Since each member of $\mathcal L_{J\setminus\{v\}}$ has size $|S|$, the sum counts
the indices $v\in J$ for which $S\in\mathcal L_{J\setminus\{v\}}$.
If $S\nsubseteq V(F_J)$, both sides are zero.

Set $\mathcal L_\varnothing=\{\varnothing\}$. The empty set is the unique transversal
of the empty partition, and~\eqref{eq:family-parity} is required only for nonempty $J$.
Now let $|J|=m\ge1$ and suppose that we have constructed $\mathcal L_I$ with both
properties for every $I\subseteq V$ with $|I|<m$.
Let $\mathcal Z_J$ be the family of all $(m-1)$-sets that occur in an odd number of the
families $\mathcal L_{J\setminus\{v\}}$, $v\in J$.
Each such set is independent in $F_J$ because $F_{J\setminus\{v\}}$ is an induced subgraph of $F_J$.

To apply Lemma~\ref{lem:fill} with $r=m-1$, note that $|V(F_J)|=km>k(m-1)$.
If $m=1$, then $r=0$ and no evenness condition is required.
If $m\ge2$, fix an $(m-2)$-set $Q\subseteq V(F_J)$. We claim that
\[
\begin{aligned}
d_{\mathcal Z_J}(Q)
&\equiv \sum_{v\in J} d_{\mathcal L_{J\setminus\{v\}}}(Q)\\
&\equiv \sum_{v\in J}\ \sum_{w\in J\setminus\{v\}}
d_{\mathcal L_{J\setminus\{v,w\}}}(Q)
\equiv 0\pmod 2.
\end{aligned}
\]
For the first congruence, consider an $(m-1)$-set $S$ containing $Q$.
If $S$ occurs in exactly $h$ of the families $\mathcal L_{J\setminus\{v\}}$, $v\in J$,
then it contributes $h$ to the first sum. By the definition of $\mathcal Z_J$, its contribution
to $d_{\mathcal Z_J}(Q)$ is $1$ if $h$ is odd and $0$ otherwise.
For each such $S$, the two contributions have the same parity.
The second congruence follows from the induction hypothesis~\eqref{eq:family-parity} applied
to each $J\setminus\{v\}$ and the set $Q$.
Finally, each ordered pair $(v,w)$ is distinct from $(w,v)$, and both give the same term
because $J\setminus\{v,w\}=J\setminus\{w,v\}$. Hence the double sum is even.

Lemma~\ref{lem:fill} now gives a family $\mathcal L_J$ of independent $m$-sets in $F_J$
such that, for every $(m-1)$-set $S\subseteq V(F_J)$, $d_{\mathcal L_J}(S)$ is odd
if and only if $S\in\mathcal Z_J$. By definition, this is exactly when the sum
on the right of~\eqref{eq:family-parity} is odd. Thus $\mathcal L_J$ satisfies~\eqref{eq:family-parity}.

To count transversals, fix $v\in J$ and form a bipartite graph $B$ with all transversals $S$
of $(P_w)_{w\in J\setminus\{v\}}$ on the left and all members $T$ of $\mathcal L_J$ on the right.
Join $S$ to $T$ if and only if $S\subseteq T$.

For a vertex $S$ on the left, its degree in $B$ is
\[
d_B(S)=|\{T\in\mathcal L_J:S\subseteq T\}|=d_{\mathcal L_J}(S).
\]
For every $w\in J\setminus\{v\}$, the set $S$ meets $P_w$, whereas every member of
$\mathcal L_{J\setminus\{w\}}$ avoids $P_w$. Thus~\eqref{eq:family-parity} gives
\[
d_B(S)\equiv\sum_{w\in J}d_{\mathcal L_{J\setminus\{w\}}}(S)
=d_{\mathcal L_{J\setminus\{v\}}}(S)\pmod 2.
\]
Since $S$ and every member of $\mathcal L_{J\setminus\{v\}}$ have size $m-1$,
the last term is $1$ if $S\in\mathcal L_{J\setminus\{v\}}$ and $0$ otherwise.
Hence $S$ has odd degree if and only if $S\in\mathcal L_{J\setminus\{v\}}$.
Thus the number of odd-degree vertices on the left equals the number of transversals
in $\mathcal L_{J\setminus\{v\}}$. Since $|J\setminus\{v\}|=m-1$, this number is odd
by the induction hypothesis.

We now show that a vertex $T$ on the right has odd degree
if and only if it is a transversal of $(P_w)_{w\in J}$.
If $T$ is such a transversal, then $T\setminus P_v$ is its
unique neighbor in $B$, so $d_B(T)=1$.
If $T$ misses a part $P_w$ with $w\in J\setminus\{v\}$,
then $d_B(T)=0$.
In the remaining case, $T$ misses $P_v$ and meets all the
other $m-1$ parts. Since $|T|=m$, exactly one of these parts
contains two vertices of $T$.
Deleting either of them gives a neighbor, so $d_B(T)=2$.

By the handshaking lemma, $B$ has an even number of vertices of odd degree.
Since an odd number of them lie on the left, an odd number must also lie on the right.
Thus $\mathcal L_J$ contains an odd number of transversals, completing the induction.
Taking $J=V$ gives an independent transversal and hence a cooperative coloring of $G_1,\ldots,G_k$.
\end{proof}

\subsection{Proof of the outerplanar upper bound}\label{sec:applications}
Every subgraph of an outerplanar graph is outerplanar,
and deleting vertices or edges cannot increase the maximum
degree.
Thus, to apply Theorem~\ref{thm:main}, it suffices to show
that every nonempty outerplanar graph $H$ of maximum degree
at most $\Delta$ without isolated vertices contains an edge
$uv$ satisfying $|N_H[u,v]|\leq\Delta+1$.

\Needspace{7\baselineskip}
The following structural lemma is an immediate consequence
of Lemma~1 in~\cite{LTW}.

\begin{lemma}\label{lem:outer}
Every nonempty outerplanar graph $H$ contains at least one of the following configurations.
\begin{enumerate}\setlength{\itemsep}{0pt}\setlength{\parsep}{0pt}
\item A vertex of degree at most one.
\item Two adjacent vertices of degree two.
\item A triangle containing a vertex of degree two.
\end{enumerate}
\end{lemma}

Write $d_H(v)$ for the number of neighbors of $v$ in $H$. We need two simple estimates. For an edge $uv$, every vertex in $N_H[u,v]$ is either an endpoint or another neighbor of an endpoint. Thus
\begin{equation}\label{eq:neighborhood}
|N_H[u,v]|\le 2+(d_H(u)-1)+(d_H(v)-1)
=d_H(u)+d_H(v).
\end{equation}
If $N_H[u]\subseteq N_H[v]$, their union is just $N_H[v]$, so
\begin{equation}\label{eq:containment}
|N_H[u,v]|=d_H(v)+1.
\end{equation}

\begin{proof}[Proof of the upper bound in Theorem~\ref{thm:outermain}]
We prove $\coop(\mathcal O_\Delta)\le\Delta+1$ for every $\Delta\ge3$. Let $H$ be a nonempty subgraph of a graph in $\mathcal O_\Delta$, with no isolated vertices. It is still outerplanar and all its degrees are at most $\Delta$. Apply Lemma~\ref{lem:outer}.

In the first case, the vertex $u$ has degree exactly one, since $H$ has no isolated vertices. If its neighbor is $v$, then $N_H[u]=\{u,v\}\subseteq N_H[v]$. Equation~\eqref{eq:containment} gives $|N_H[u,v]|\le\Delta+1$.

In the second case, let $u,v$ be the two adjacent vertices of degree two. By~\eqref{eq:neighborhood},
\[
|N_H[u,v]|\le2+2=4\le\Delta+1.
\]
The last inequality uses $\Delta\ge3$.

In the third case, let $u$ be the vertex of degree two in the triangle, and let its neighbors be $v,w$. The vertices $v,w$ are adjacent, so
\[
N_H[u]=\{u,v,w\}\subseteq N_H[v].
\]
Equation~\eqref{eq:containment} again gives $|N_H[u,v]|\le\Delta+1$.

Every possible $H$ therefore has the edge required by Theorem~\ref{thm:main} with $k=\Delta+1$. Hence $\coop(\mathcal O_\Delta)\le\Delta+1$ for all $\Delta\ge3$. \end{proof}

For $\Delta=3$, the construction of three subcubic trees in~\cite{BLXZ} gives
\[
4\le\coop(\mathcal T_3)\le\coop(\mathcal O_3)\le4.
\]
This proves the first equality in Theorem~\ref{thm:outermain}. The next section supplies the lower bound for $\Delta=4$.

\section{A lower bound from trees of maximum degree four}\label{sec:trees}
We follow the terminology of Hell and Zhu~\cite{HZ}.
Let $M$ be a loopless multigraph and let $\lambda:E(M)\to[k]$ be an edge coloring, where $[k]=\{1,\ldots,k\}$.
A vertex coloring $\varphi:V(M)\to[k]$ is \emph{adapted to $\lambda$} if no edge $e=uv$ satisfies
\[
\varphi(u)=\varphi(v)=\lambda(e).
\]
Neither coloring is required to be proper. When $\lambda$ is fixed, we call $\varphi$ an \emph{adapted coloring}.

As observed by Bradshaw~\cite[Section~2]{Bradshaw}, cooperative coloring can be expressed in terms of adapted coloring.
Given graphs $G_1,\ldots,G_k$ on a common vertex set $V$, form a multigraph $M$ on $V$ by including one edge of color $i$ for each edge of $G_i$.
If an edge belongs to several graphs, retain a separate copy for each of them.
Then $G_1,\ldots,G_k$ admit a cooperative coloring if and only if $M$ admits an adapted coloring.
Indeed, given a cooperative coloring $(I_1,\ldots,I_k)$, assign to each vertex $v$ any color $i$ with $v\in I_i$.
Since $I_i$ is independent in $G_i$, no edge of color $i$ has both endpoints colored $i$.
Conversely, an adapted coloring $\varphi$ gives a cooperative coloring
$(\varphi^{-1}(1),\ldots,\varphi^{-1}(k))$.

The \emph{color-$i$ subgraph} of $M$ is the spanning subgraph formed by the edges of color $i$.
We say that a vertex is \emph{isolated in color $i$} if it is isolated in this subgraph.
To prove Proposition~\ref{prop:trees}, we first construct an edge-colored multigraph with no adapted coloring in which each of the four color subgraphs is a forest of maximum degree four.

\subsection{A restriction on two vertices}
\begin{lemma}\label{lem:pair}
There exists a multigraph $R$ with an edge coloring
$\lambda:E(R)\to[4]$ and two vertices $x,y$ isolated
in colors $3$ and $4$ such that every adapted coloring
assigns color $3$ or $4$ to at least one of $x,y$.
Each color subgraph of $R$ is a forest of maximum
degree at most four.
\end{lemma}

\begin{proof}
We use the following observation.
Suppose that $p$ and $q$ are joined by two edges of colors
$i$ and $j$, where $i\ne j$, and that $qr$ and $pr$ have
colors $i$ and $j$, respectively.
If $\varphi$ is an adapted coloring in which $p,q,r$
all receive colors in $\{i,j\}$, then
$\varphi(p)=i$ and $\varphi(q)=j$.
Indeed, if $\varphi(p)=j$, then both $q$ and $r$
must receive $i$, contrary to the edge $qr$ of color $i$. The edge $pq$ of color $i$
now forces $\varphi(q)=j$.

Let $Q$ be the multigraph in Figure~\ref{fig:gadget}. Each color subgraph is a forest
of maximum degree at most four, and $0,1,2$ are isolated in colors $1$ and $2$.
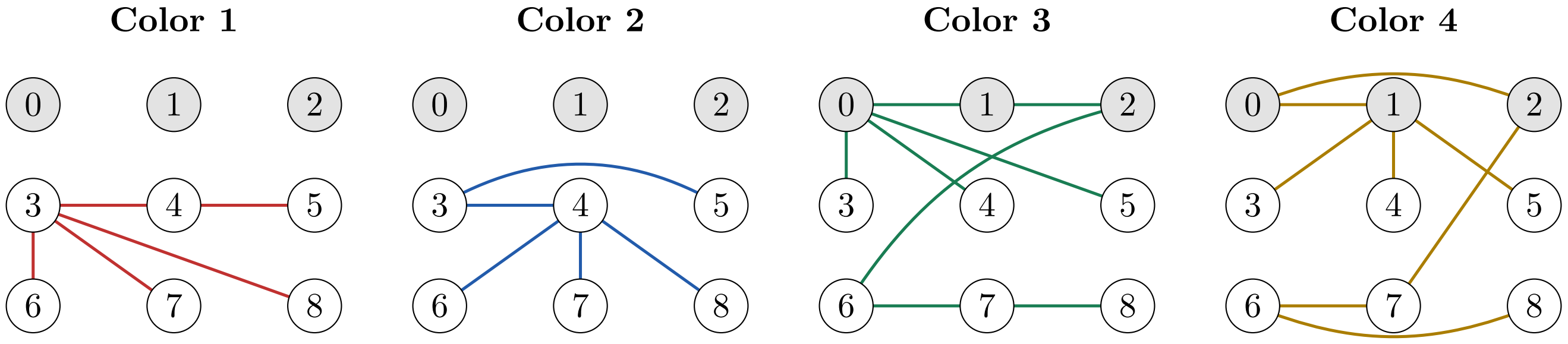
\begin{figure}[!htbp]
\centering
\begin{tikzpicture}[x=.87cm,y=1.12cm]
\forestpanel{0,0}{Color 1}{\foreach \a/\b in {3/4,4/5,3/6,3/7,3/8}{\draw[edge,one] (p\a)--(p\b);}}
\forestpanel{5.2,0}{Color 2}{\foreach \a/\b in {3/4,4/6,4/7,4/8}{\draw[edge,two] (p\a)--(p\b);}\draw[edge,two] (p3) to[bend left=30] (p5);}
\forestpanel{10.4,0}{Color 3}{\foreach \a/\b in {0/1,1/2,0/3,0/4,0/5,6/7,7/8}{\draw[edge,three] (p\a)--(p\b);}\draw[edge,three] (p2) to[bend right=22] (p6);}
\forestpanel{15.6,0}{Color 4}{\foreach \a/\b in {0/1,1/3,1/4,1/5,2/7,6/7}{\draw[edge,four] (p\a)--(p\b);}\draw[edge,four] (p0) to[bend left=22] (p2);\draw[edge,four] (p6) to[bend right=22] (p8);}
\end{tikzpicture}
\caption{The four color subgraphs of $Q$. The shaded vertices are isolated in colors $1$ and $2$.}
\label{fig:gadget}
\end{figure}

We claim that at least one of $0,1,2$ receives color $1$ or $2$ in every adapted coloring of $Q$.
Otherwise, the observation applied to $(0,1,2)$ gives $\varphi(0)=3$ and $\varphi(1)=4$.
The edges from $0$ and $1$ to $3,4,5$ force these three vertices to use only $1$ and $2$.
Applying the observation to $(3,4,5)$ gives $\varphi(3)=1$ and $\varphi(4)=2$.
In turn, $6,7,8$ can use only $3$ and $4$, so the same observation gives
$\varphi(6)=3$ and $\varphi(7)=4$. The edge $26$ of color $3$ and the edge $27$ of color $4$
now exclude both possible colors at $2$, a contradiction.

\begin{figure}[!ht]
\centering
\begin{tikzpicture}[x=1.54cm,y=1.10cm,pt/.style={circle,draw,fill=white,inner sep=0pt,minimum size=19pt,font=\normalsize},specifiedvertex/.style={circle,draw,fill=gray!22,inner sep=0pt,minimum size=6pt},qbox/.style={draw,rounded corners=3pt}]
\coordinate (x) at (-3.1,0); \coordinate (y) at (3.1,0);
\draw[qbox] (-1.25,1.1) rectangle (1.25,2.0);
\draw[qbox] (-1.25,-2.0) rectangle (1.25,-1.1);
\node[font=\small] at (0,2.25) {$Q^{(1)}$};
\node[font=\small] at (0,-2.25) {$Q^{(2)}$};
\foreach \k/\p in {1/-0.75,2/0,3/0.75}{
 \coordinate (t\k) at (\p,1.55); \coordinate (b\k) at (\p,-1.55);
 \draw[edge,one] (x)--(t\k); \draw[edge,two] (y)--(t\k);
 \draw[edge,two] (x)--(b\k); \draw[edge,one] (y)--(b\k);
}
\draw[edge,one] (x) to[bend left=9] (y);
\draw[edge,two] (x) to[bend right=9] (y);
\foreach \k in {1,2,3}{\node[specifiedvertex] at (t\k) {};\node[specifiedvertex] at (b\k) {};}
\node[pt] at (x) {$x$}; \node[pt] at (y) {$y$};
\node[font=\small,one] at (-2.35,-2.1) {\rule{0.8cm}{0.8pt}\; color 1};
\node[font=\small,two] at (2.35,-2.1) {\rule{0.8cm}{0.8pt}\; color 2};
\end{tikzpicture}
\caption{Construction of $R$. The shaded vertices in each copy of $Q$ correspond to $0,1,2$.}
\label{fig:R}
\end{figure}
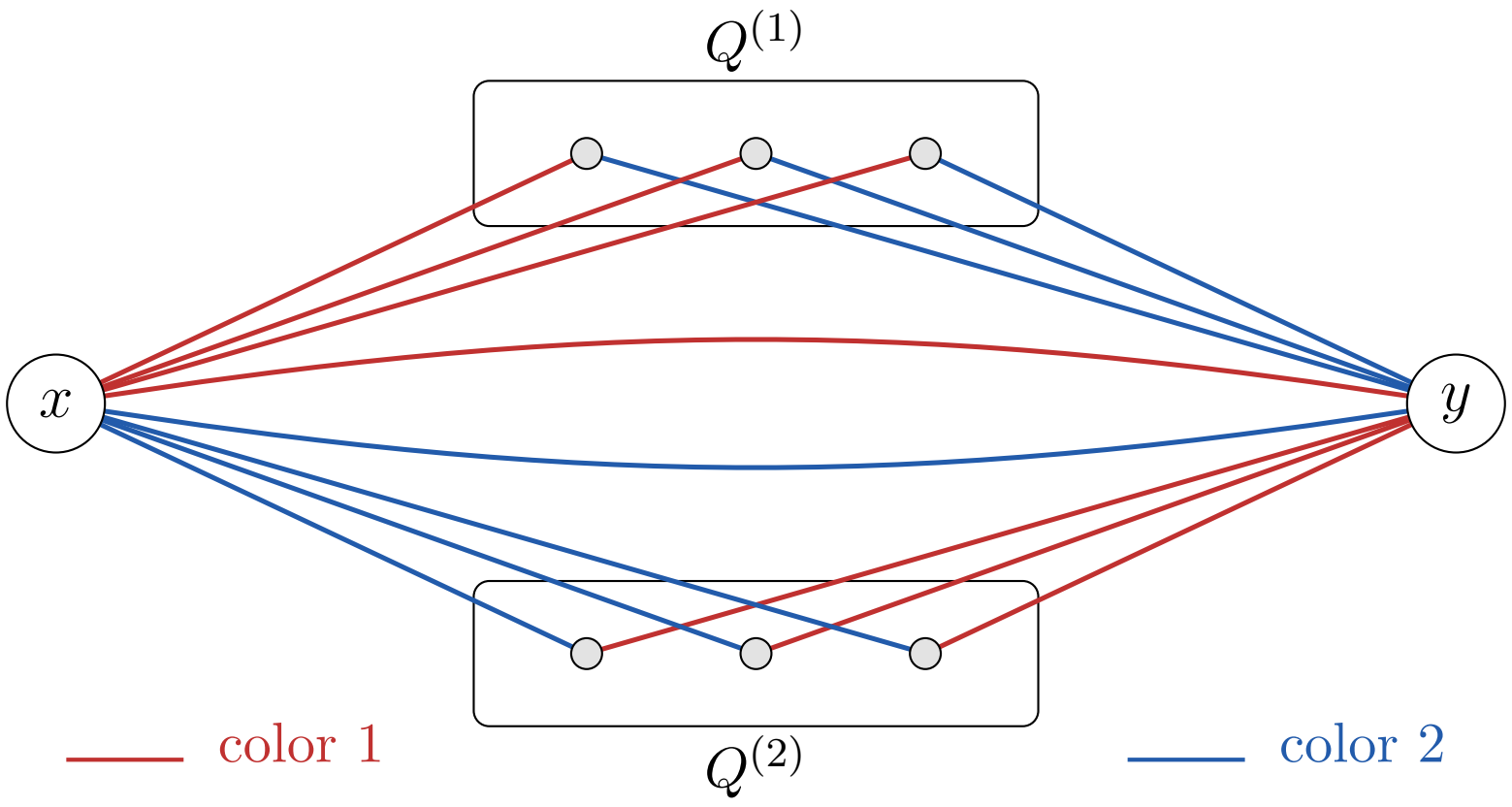

To construct $R$, take two disjoint copies $Q^{(1)},Q^{(2)}$ of $Q$ and two new vertices $x,y$ as in Figure~\ref{fig:R}.
Join $x$ and $y$ by two edges, one of color $1$ and one of color $2$.
Join $x$ to the three shaded vertices of $Q^{(1)}$ by edges of color $1$ and
$y$ to the same vertices by edges of color $2$. For \(Q^{(2)}\), join \(x\) to its three shaded vertices by edges of color 2 and \(y\) to the same vertices by edges of color 1.

In each of colors $1$ and $2$, the new edges form a tree on previously isolated vertices, with $x$ and $y$ of degree four. Both $x$ and $y$ are isolated in colors $3$ and $4$.

If $x,y$ both receive colors in $\{1,2\}$, they must receive distinct colors.
If $\varphi(x)=1$ and $\varphi(y)=2$, the three shaded vertices in $Q^{(1)}$ all avoid
$1$ and $2$, contrary to the claim. The reverse assignment gives the same contradiction in $Q^{(2)}$.
\end{proof}

\Needspace{9\baselineskip}
\subsection{Four trees with no cooperative coloring}
\begin{proof}[Proof of Proposition~\ref{prop:trees}]
Take eight pairwise vertex-disjoint copies $R_1,\ldots,R_8$ of $R$.
For each $i\in[8]$, let $x_i$ and $y_i$ be the copies of $x$ and $y$ in $R_i$, respectively.
By Lemma~\ref{lem:pair}, at least one of $x_i,y_i$ receives color $3$ or $4$ in every adapted coloring of $R_i$.

Add a new vertex $v$. The vertices in $\{v\}\cup\{x_i,y_i:i\in[8]\}$ are all isolated in both
the color-$3$ and color-$4$ subgraphs. On this vertex set, add the two trees shown in
Figure~\ref{fig:twotrees} to obtain $H$. Since each tree has maximum degree four,
each color subgraph of $H$ is a forest of maximum degree at most four.

\begin{figure}[!htbp]
\centering
\begin{tikzpicture}[x=.94cm,y=.99cm,
 treevertex/.style={circle,draw,fill=white,minimum size=22pt,inner sep=1pt,font=\small}]
\foreach \offset/\col/\num/\first/\second/\low/\high in
 {0/three/3/1/2/4/6,9.6/four/4/2/1/6/4}{
 \begin{scope}[xshift=\offset cm]
 \node[treevertex] (root) at (0,0) {$v$};
 \foreach \t/\s/\letter in {1/-1/x,2/1/y}{
   \pgfmathtruncatemacro{\midindex}{2+\t}
   \pgfmathtruncatemacro{\lowindex}{\low+\t}
   \pgfmathtruncatemacro{\highindex}{\high+\t}
   \node[treevertex] (X\t) at ({.62*\s},-1.08) {$\letter_{\first}$};
   \node[treevertex] (b\t) at ({2.35*\s},-1.08) {$y_{\midindex}$};
   \node[treevertex] (Y\t) at ({2.35*\s},-2.20) {$\letter_{\second}$};
   \node[treevertex] (a\t) at ({1.23*\s},-3.30) {$x_{\midindex}$};
   \node[treevertex] (E\t) at ({2.68*\s},-3.30) {$x_{\highindex}$};
   \node[treevertex] (F\t) at ({3.97*\s},-3.30) {$y_{\highindex}$};
   \node[treevertex] (C\t) at ({.58*\s},-4.42) {$x_{\lowindex}$};
   \node[treevertex] (D\t) at ({1.89*\s},-4.42) {$y_{\lowindex}$};
   \draw[edge,\col] (X\t)--(root)--(b\t)--(Y\t)--(a\t)
      (E\t)--(Y\t)--(F\t) (C\t)--(a\t)--(D\t);
 }
 \node[font=\small] at (0,-5.15) {Color $\num$};
 \end{scope}
}
\end{tikzpicture}
\caption{The two trees added to the eight copies of $R$. For each $i$, the vertices $x_i,y_i$ belong to $R_i$.}
\label{fig:twotrees}
\end{figure}
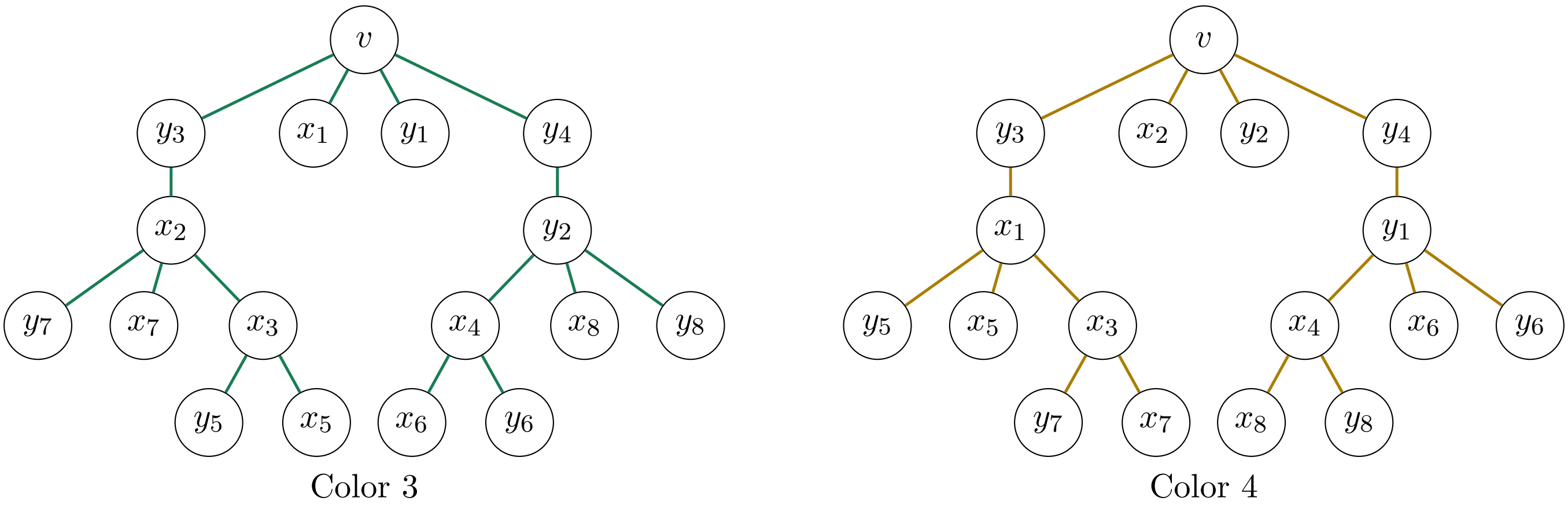

Suppose that \(\varphi(v)=3\) in an adapted coloring of \(H\). Then \(x_1,y_1,y_3,y_4\) all avoid color 3. By Lemma 3.1 applied to \(R_1\), at least one of \(x_1,y_1\) receives color 4.
Suppose first that \(\varphi(x_1)=4\). The four neighbors \(x_3,y_3,x_5,y_5\) of \(x_1\) in color 4 all avoid color 4. Since \(y_3\) also avoids color 3, Lemma 3.1 applied to \(R_3\) gives \(\varphi(x_3)=3\). The color-3 edges \(x_3x_5\) and \(x_3y_5\) then force both \(x_5\) and \(y_5\) to avoid color 3. This contradicts Lemma 3.1 applied to \(R_5\).
If \(\varphi(y_1)=4\), a similar argument yields a contradiction to Lemma 3.1 applied to \(R_6\).

Interchanging the indices $1$ and $2$, $5$ and $7$, and
$6$ and $8$ interchanges the two trees in
Figure~\ref{fig:twotrees}.
Since the restriction in Lemma~\ref{lem:pair} is symmetric
in colors $3$ and $4$, the same argument with these two
colors interchanged shows that $\varphi(v)\ne4$.
Hence $\varphi(v)\in\{1,2\}$.

Take a second copy of $H$, interchange edge colors $1$ and $3$ and edge colors $2$ and $4$
in this copy, and identify the two copies of $v$. The second copy requires $v$ to receive
a color in $\{3,4\}$, so no adapted coloring exists. The two copies share only $v$, so each
color subgraph is still a forest. At $v$, the edges of colors $1$ and $2$ come from the second
copy and those of colors $3$ and $4$ from the first. Hence $v$ has degree four in each color subgraph.
Thus we obtain four forests of maximum degree four on a common vertex set with no cooperative coloring.

Finally, in each forest choose a vertex of degree at most one from each component and
join the chosen vertices in a path. This gives a tree on the same vertex set.
Each chosen vertex now has degree at most three, so the maximum degree remains four.
A cooperative coloring of the four trees would also be a cooperative coloring of the
four forests, a contradiction.
\end{proof}

\Needspace{5\baselineskip}
Proposition~\ref{prop:trees} and the upper bound in Section~\ref{sec:criterion} give
\[
5\le\coop(\mathcal T_4)\le\coop(\mathcal O_4)\le5.
\]
This proves the second equality in Theorem~\ref{thm:outermain} and Corollary~\ref{cor:trees}.

\section*{Declaration of AI Use}

During the preparation of this manuscript, the authors used
ChatGPT (OpenAI) to improve the clarity and readability of
the text and to assist with TikZ code.
With continuous input and guidance from the authors,
ChatGPT was also used to assist in developing the proofs
and verifying mathematical arguments and constructions.
The authors reviewed and edited the content as needed and
take full responsibility for the content of the manuscript.


\begin{thebibliography}{99}
\setlength{\itemsep}{5pt}\setlength{\parskip}{0pt}
\bibitem{ABCHJ}
R. Aharoni, E. Berger, M. Chudnovsky, F. Havet, and Z. Jiang,
Cooperative colorings of trees and of bipartite graphs,
\emph{Electronic Journal of Combinatorics} \textbf{27} (2020), Paper P1.41.
\href{https://doi.org/10.37236/8111}{doi.org/10.37236/8111}.

\bibitem{ABZ}
R. Aharoni, E. Berger, and R. Ziv,
Independent systems of representatives in weighted graphs,
\emph{Combinatorica} \textbf{27} (2007), 253--267.
\href{https://doi.org/10.1007/s00493-007-2086-y}{doi.org/10.1007/s00493-007-2086-y}.

\bibitem{AHHS}
R. Aharoni, R. Holzman, D. Howard, and P. Spr\"ussel,
Cooperative colorings and independent systems of representatives,
\emph{Electronic Journal of Combinatorics} \textbf{22} (2015), Paper P2.27.
\href{https://doi.org/10.37236/2488}{doi.org/10.37236/2488}.


\bibitem{BLLZ}
X. Bai, B. Li, W. Liu, and X. Zhang,
Hypergraph cooperative coloring,
\emph{Discrete Applied Mathematics} \textbf{390} (2026), 82--87.
\href{https://doi.org/10.1016/j.dam.2026.04.010}{doi.org/10.1016/j.dam.2026.04.010}.

\bibitem{BLXZ}
X. Bai, B. Li, C. Xu, and X. Zhang,
Cooperative coloring of some graph families,
\emph{Discrete Mathematics} \textbf{347} (2024), Article 113973.
\href{https://doi.org/10.1016/j.disc.2024.113973}{doi.org/10.1016/j.disc.2024.113973}.

\bibitem{BCGM}
T. Bartnicki, S. Czerwi\'nski, J. Grytczuk, and Z. Miechowicz,
Cooperative coloring of matroids,
\href{https://arxiv.org/abs/2303.08776}{arXiv:2303.08776} (2023).

\bibitem{Bradshaw}
P. Bradshaw,
Cooperative colorings of forests,
\emph{Electronic Journal of Combinatorics} \textbf{30} (2023), Paper P1.23.
\href{https://doi.org/10.37236/11461}{doi.org/10.37236/11461}.

\bibitem{BM}
P. Bradshaw and T. Masa\v{r}\'ik,
Single-conflict colorings of degenerate graphs,
\emph{Journal of Graph Theory} \textbf{109} (2025), 170--183.
\href{https://doi.org/10.1002/jgt.23025}{doi.org/10.1002/jgt.23025}.

\bibitem{Haxell}
P. E. Haxell,
A note on vertex list colouring,
\emph{Combinatorics, Probability and Computing} \textbf{10} (2001), 345--347.
\href{https://doi.org/10.1017/S0963548301004758}{doi.org/10.1017/S0963548301004758}.

\bibitem{HZ}
P. Hell and X. Zhu,
On the adaptable chromatic number of graphs,
\emph{European Journal of Combinatorics} \textbf{29} (2008), 912--921.
\href{https://doi.org/10.1016/j.ejc.2007.11.015}{doi.org/10.1016/j.ejc.2007.11.015}.

\bibitem{LTW}
K.-W. Lih, L.-D. Tong, and W.-F. Wang,
The linear 2-arboricity of outerplanar graphs,
\emph{Ars Combinatoria} \textbf{73} (2004), 13--22.

\bibitem{LS}
P.-S. Loh and B. Sudakov,
Independent transversals in locally sparse graphs,
\emph{Journal of Combinatorial Theory, Series B} \textbf{97} (2007), 904--918.
\href{https://doi.org/10.1016/j.jctb.2007.02.003}{doi.org/10.1016/j.jctb.2007.02.003}.

\end{thebibliography}
\end{document}